\documentclass[11pt]{article}
\usepackage[a4paper,margin=1in]{geometry}
\usepackage[T1]{fontenc}
\usepackage[utf8]{inputenc}
\usepackage{lmodern}
\usepackage{amsmath,amssymb,amsthm}
\usepackage{tikz}
\usepackage[colorlinks=true,linkcolor=blue,urlcolor=blue,citecolor=blue]{hyperref}
\hypersetup{pdftitle={A sharp lower bound for line graphs and counterexamples to two claw-free Randic conjectures},pdfauthor={Aleksandar Ilic}}

\newtheorem{theorem}{Theorem}[section]
\newtheorem{lemma}[theorem]{Lemma}
\newtheorem{proposition}[theorem]{Proposition}

\newtheorem{conjecture}[theorem]{Conjecture}
\theoremstyle{definition}
\newtheorem{construction}[theorem]{Construction}
\newtheorem{problem}[theorem]{Problem}
\theoremstyle{remark}
\newtheorem{remark}[theorem]{Remark}

\newcommand{\Rp}{R'}
\newcommand{\kzero}{545}
\newcommand{\ratiofivesevensix}{0.24951}

\title{A sharp lower bound for line graphs and counterexamples\\ to two claw-free Randi\'c conjectures}
\author{Aleksandar Ili\'c\\[2pt] {\normalsize Meta Inc, USA}\\[1pt] {\normalsize\href{mailto:aleksandari@gmail.com}{\texttt{aleksandari@gmail.com}}}}
\date{30 November 2026}

\begin{document}
\maketitle

\begin{abstract}
The Randi\'c index of a graph $G$ is $R(G)=\sum_{uv\in E(G)}(d(u)d(v))^{-1/2}$. Zhang and Wu conjectured that $R(L(G))\ge R(G)$ for every connected graph $G$ of minimum degree at least two, with equality only for cycles, and that $R(G)>|V(G)|/4$ for every connected claw-free graph $G$. We prove the first conjecture in the stronger form
\[
R(L(G))\ \ge\ H(L(G))\ \ge\ \Rp(L(G))\ \ge\ \tfrac12|V(G)|\ \ge\ R(G),
\]
where $H$ is the harmonic index and $\Rp$ is the modified Randi\'c index; the proof is a short double count over the cliques of $L(G)$ formed by the edges at each vertex. We disprove the second conjecture, and a stronger conjecture of the same authors, with an explicit infinite family of connected claw-free graphs satisfying $R(G)<|V(G)|/4$. These graphs are line graphs of multigraphs, and along the family $R(G)/|V(G)|\to 13/56$.
\end{abstract}

\section{Introduction}

All graphs are finite and simple unless stated otherwise. For a graph $G$ we write $n=|V(G)|$, $m=|E(G)|$, $d(v)$ for the degree of a vertex $v$, and $\delta(G)$, $\Delta(G)$ for the minimum and maximum degree. The \emph{line graph} $L(G)$ has vertex set $E(G)$, two edges being adjacent when they share an end. A graph is \emph{claw-free} if it has no induced $K_{1,3}$; every line graph is claw-free; see the survey~\cite{FFR}. For a graph $X$ without isolated vertices we use three degree-based indices,
\begin{gather*}
R(X)=\sum_{uv\in E(X)}\frac{1}{\sqrt{d(u)d(v)}},\qquad
H(X)=\sum_{uv\in E(X)}\frac{2}{d(u)+d(v)},\\
\Rp(X)=\sum_{uv\in E(X)}\frac{1}{\max\{d(u),d(v)\}}.
\end{gather*}
Since $1/\max\{a,b\}\le 2/(a+b)\le 1/\sqrt{ab}\le \frac12(1/a+1/b)$ for $a,b>0$, summing over the edges gives
\begin{equation}\label{eq:basic}
\Rp(X)\le H(X)\le R(X)\le \tfrac12|V(X)|,
\end{equation}
because each vertex $v$ contributes $d(v)$ terms $1/(2d(v))$ to the last sum.

\paragraph{Background.} The Randi\'c index~\cite{Randic} is one of the most studied degree-based graph invariants; see the survey~\cite{LiShi}. For graphs of order $n$ without isolated vertices, $R(G)\ge\sqrt{n-1}$~\cite{BollobasErdos}. Since the star $K_{1,n-1}$ attains this bound, a lower bound linear in $n$ requires structural assumptions that rule out large induced stars, such as claw-freeness. The harmonic index first appeared in connection with conjectures of the computer program Graffiti~\cite{Fajtlowicz87}; see the survey~\cite{AliZhongGutman}. The modified Randi\'c index $\Rp$ was introduced by Dvo\v{r}\'ak, Lidick\'y and \v{S}krekovski~\cite{DLS} in their work on the Randi\'c index and the diameter.

Comparing an invariant of $G$ with the same invariant of $L(G)$ has a long history. For the Wiener index $W$, Cohen, Dimitrov, Krakovski, \v{S}krekovski and Vuka\v{s}inovi\'c~\cite{CDKSV} proved that $W(L(G))\ge W(G)$ whenever $\delta(G)\ge2$, and Wu~\cite{Wu} proved that, for connected $G$ with $\delta(G)\ge2$, equality holds only for cycles; Conjecture~\ref{conj:line} below is the analogous statement for the Randi\'c index. Degree-based indices of $G$ and $L(G)$ were compared for the first Zagreb, harmonic and geometric--arithmetic indices~\cite{CGPPS}, the general sum-connectivity index~\cite{Chen} and the general Randi\'c index~\cite{LiangWu}.

For the Randi\'c index, Zhang and Wu~\cite{ZhangWu} proved that $R(L(G))\le n(n-1)/4$ for every graph of order $n\ge3$, with equality only for $K_n$, and that $R(L(T))>n/4$ for every tree $T$ of order $n\ge3$; they also proposed six conjectures. Their harmonic tree conjecture, $H(L(T))>n/4$, was proved by Wang, Wu and Wang~\cite{WangWuWang}, who obtained the same bound for unicyclic graphs, and Zou and Zhong~\cite{ZouZhong} proved a lower bound for $\Rp(L(T))$ that implies both tree results. We consider the following three conjectures of~\cite{ZhangWu}.

\begin{conjecture}[{\cite[Conjecture~5]{ZhangWu}}]\label{conj:line}
If $G$ is a connected graph of order $n\ge3$ with $\delta(G)\ge2$, then $R(L(G))\ge R(G)$, with equality if and only if $G\cong C_n$.
\end{conjecture}

\begin{conjecture}[{\cite[Conjecture~4]{ZhangWu}}]\label{conj:quarter}
Every connected claw-free graph $G$ of order $n\ge2$ satisfies $R(G)>n/4$.
\end{conjecture}

\begin{conjecture}[{\cite[Conjecture~3]{ZhangWu}}]\label{conj:f}
Every connected claw-free graph $G$ of order $n\ge2$ satisfies $R(G)\ge f(n)$, where
\[
f(2r+1)=\frac{r-1}{2}+\sqrt r,\qquad
f(2r)=\frac{(r-1)(r-2)}{2r}+\frac{r-1}{\sqrt r}+\sqrt{\frac{r-1}{r}}.
\]
\end{conjecture}

Here $f(n)=R(L(T_n))$, where $T_{2r+1}$ is the star $K_{1,r}$ with every edge subdivided once and $T_{2r}$ is obtained from $T_{2r+1}$ by deleting one leaf; thus the order of the tree $T_n$, not of its line graph, is the argument of $f$. Since $f(2r+1)-\frac{2r+1}{4}=\sqrt r-\frac34$ and $f(2r)-\frac{2r}{4}=\frac{r-1}{\sqrt r}+\sqrt{\frac{r-1}{r}}+\frac1r-\frac32$, we have $f(n)>n/4$ for all $n\ge3$ (for even $n=2r$ with $r\ge4$ use $(r-1)/\sqrt r\ge\frac32$, and check $r=2,3$ directly). Hence Conjecture~\ref{conj:f} implies Conjecture~\ref{conj:quarter} for $n\ge3$.

Liang and Wu~\cite[Theorems~1.4 and~1.5]{LiangWu} proved the inequality of Conjecture~\ref{conj:line}, without the equality case, under the additional assumption $\Delta(G)\le\delta(G)^2-2\delta(G)+2$, and proved the strict inequality for graphs obtained from a graph of minimum degree at least $3$ (respectively $6$) by subdividing every edge once (respectively at least once). Our first result settles Conjecture~\ref{conj:line} in full.

\begin{theorem}\label{thm:line}
Let $G$ be a graph of order $n$ with $\delta(G)\ge2$. Then
\begin{equation}\label{eq:chain}
R(L(G))\ \ge\ H(L(G))\ \ge\ \Rp(L(G))\ \ge\ \frac n2\ \ge\ R(G).
\end{equation}
Moreover, $H(L(G))=n/2$ if and only if every component of $G$ is a cycle. Consequently $R(L(G))=R(G)$ if and only if every component of $G$ is a cycle; in particular, Conjecture~\ref{conj:line} is true.
\end{theorem}

Our second result shows that Conjectures~\ref{conj:quarter} and~\ref{conj:f} fail.

\begin{theorem}\label{thm:counter}
For all positive integers $s,k$ with $1/\sqrt s+1/\sqrt k\le 1/12$, the connected claw-free graph $G_{s,k}$ of order $7sk$ defined in Construction~\ref{constr} satisfies $R(G_{s,k})<7sk/4$. Consequently, Conjectures~\ref{conj:quarter} and~\ref{conj:f} are false.
\end{theorem}

The smallest graph allowed by the hypothesis is $G_{576,576}$, of order $2{,}322{,}432$: by the AM--GM inequality, $1/12\ge 1/\sqrt s+1/\sqrt k\ge 2(sk)^{-1/4}$, so $sk\ge 24^4=576^2$, with equality only for $s=k=576$.

\section{Proof of Theorem~\ref{thm:line}}

\begin{lemma}\label{lem:scalar}
For real numbers $x,y\ge\lambda>0$,
\[
\frac{2}{x+y}\ \ge\ \frac{1}{\max\{x,y\}}\ \ge\ \frac1x+\frac1y-\frac1\lambda .
\]
The first inequality is an equality if and only if $x=y$, and the second if and only if $\min\{x,y\}=\lambda$.
\end{lemma}

\begin{proof}
We may assume $x\ge y$. Then $\frac{2}{x+y}-\frac1x=\frac{x-y}{x(x+y)}\ge0$, with equality if and only if $x=y$, and $\frac1x-\bigl(\frac1x+\frac1y-\frac1\lambda\bigr)=\frac1\lambda-\frac1y\ge0$, with equality if and only if $y=\lambda$.
\end{proof}

\begin{proof}[Proof of Theorem~\ref{thm:line}]
For an edge $e=uv$ of $G$ let $q(e)=d(u)+d(v)-2$; this is the degree of $e$ in $L(G)$. For a vertex $v$ let $E_v$ be the set of the $d(v)$ edges incident with $v$; it induces a clique in $L(G)$. Two distinct edges of a simple graph share at most one end, so every edge of $L(G)$ joins two members of exactly one set $E_v$. Moreover, if $e=vu\in E_v$, then $q(e)=d(v)+d(u)-2\ge d(v)$ because $d(u)\ge2$.

Hence we may apply Lemma~\ref{lem:scalar} with $\lambda=d(v)$ to every pair $\{e,f\}\subseteq E_v$. In the following formula, the equality holds because, as noted above, each edge of $L(G)$ joins two members $e,f$ of exactly one set $E_v$ and contributes $1/\max\{q(e),q(f)\}$ to $\Rp(L(G))$; the inequality follows by applying Lemma~\ref{lem:scalar} to each term:
\begin{equation}\label{eq:count}
\Rp(L(G))=\sum_{v\in V(G)}\ \sum_{\{e,f\}\subseteq E_v}\frac{1}{\max\{q(e),q(f)\}}
\ \ge\ \sum_{v\in V(G)}\ \sum_{\{e,f\}\subseteq E_v}\Bigl(\frac{1}{q(e)}+\frac{1}{q(f)}-\frac{1}{d(v)}\Bigr).
\end{equation}
For fixed $v$, each $e\in E_v$ lies in $d(v)-1$ of the $\binom{d(v)}2$ pairs, so the right-hand side equals
\[
\sum_{v}\ (d(v)-1)\sum_{e\in E_v}\frac{1}{q(e)}\ -\ \sum_{v}\frac{d(v)-1}{2}.
\]
An edge $e=uv$ belongs to $E_u$ and to $E_v$, so the first double sum is $\sum_{uv\in E(G)}\bigl((d(u)-1)+(d(v)-1)\bigr)/q(uv)=\sum_{e\in E(G)}1=m$. The second sum is $\frac12(2m-n)$. Therefore $\Rp(L(G))\ge m-(m-\frac n2)=\frac n2$. The vertex $e$ of $L(G)$ has degree $q(e)\ge2$, so~\eqref{eq:basic} applies to $L(G)$ and to $G$ and yields the remaining inequalities in~\eqref{eq:chain}.

Suppose $H(L(G))=n/2$. Then $H(L(G))=\Rp(L(G))=n/2$, so both inequalities of Lemma~\ref{lem:scalar} are equalities for every pair $\{e,f\}\subseteq E_v$, that is, $q(e)=q(f)=d(v)$. As $d(v)\ge2$, every edge $e=vu\in E_v$ lies in such a pair, so $q(e)=d(v)$ and hence $d(u)=2$. Every vertex is a neighbour of some vertex, so $G$ is $2$-regular, i.e.\ a disjoint union of cycles. Conversely, if every component of $G$ is a cycle, then $L(G)\cong G$ and all five quantities in~\eqref{eq:chain} equal $n/2$. Finally, $R(L(G))=R(G)$ forces equality throughout~\eqref{eq:chain}, in particular $H(L(G))=n/2$.
\end{proof}

\begin{remark}\label{rem:line}
The assumption $\delta(G)\ge2$ in Theorem~\ref{thm:line} cannot be dropped: $R(K_{1,3})=\sqrt3>\frac32=R(L(K_{1,3}))$.
\end{remark}

\section{The counterexample}

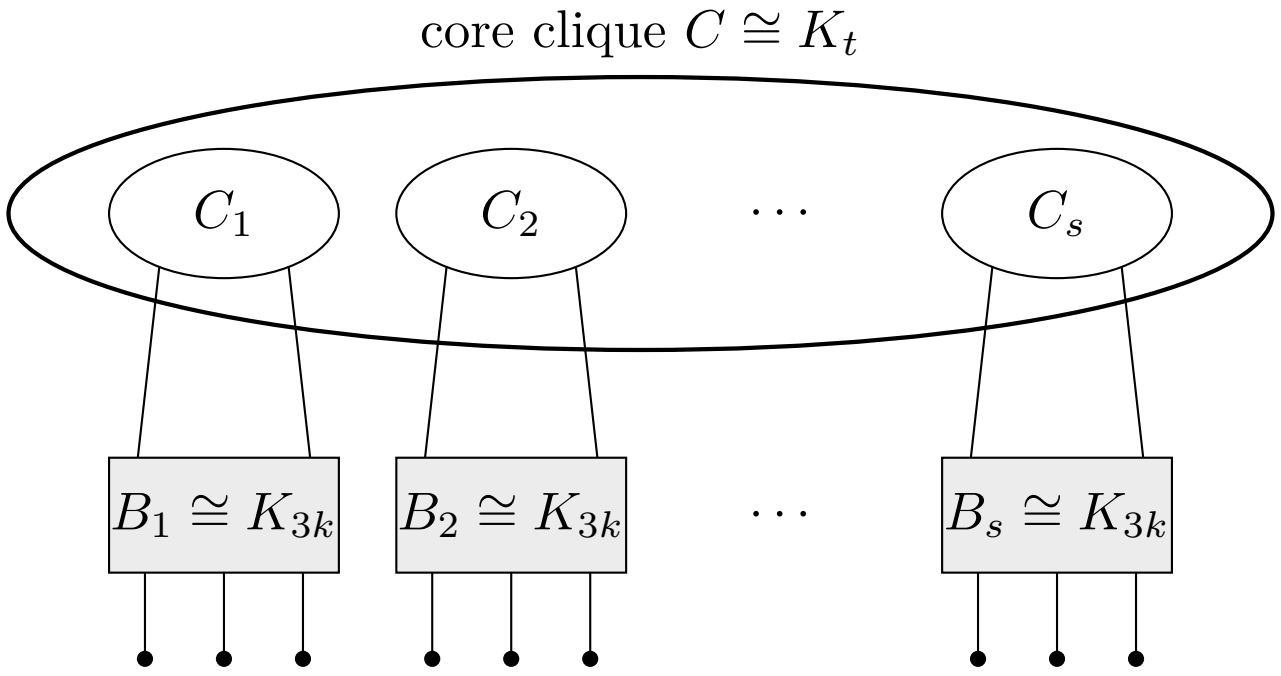
\begin{figure}[ht]
\centering
\begin{tikzpicture}[scale=0.95,every node/.style={font=\small}]
\draw[thick] (0,0) ellipse (4.4 and 0.95);
\node at (0,1.25) {core clique $C\cong K_t$};
\foreach \x/\lab in {-2.9/1,-0.9/2,2.9/s}{
  \draw (\x,0) ellipse (0.8 and 0.45);
  \node at (\x,0) {$C_{\lab}$};
  \draw (\x-0.45,-0.37) -- (\x-0.6,-1.7);
  \draw (\x+0.45,-0.37) -- (\x+0.6,-1.7);
  \draw[fill=gray!15] (\x-0.8,-2.5) rectangle (\x+0.8,-1.7);
  \node at (\x,-2.1) {$B_{\lab}\cong K_{3k}$};
  \foreach \d in {-0.55,0,0.55}{
    \draw (\x+\d,-2.5) -- (\x+\d,-3.1);
    \fill (\x+\d,-3.1) circle (1.6pt);
  }
}
\node at (1.0,0) {$\cdots$};
\node at (1.0,-2.1) {$\cdots$};
\end{tikzpicture}
\caption{The graph $G_{s,k}$. Each $B_i$ is completely joined to $C_i$ and to no other vertex of $C$, and every vertex of every $B_i$ carries one pendant vertex.}
\label{fig:G}
\end{figure}

\begin{construction}\label{constr}
Let $s,k\ge1$ and $t=sk$. Take a clique $C$ on $t$ vertices, partitioned into $s$ sets $C_1,\dots,C_s$ of size $k$. For each $i$, add a clique $B_i$ on $3k$ new vertices and join every vertex of $B_i$ to every vertex of $C_i$. Finally, attach a new pendant vertex to every vertex of $B_1\cup\dots\cup B_s$. Denote the resulting graph by $G_{s,k}$ (Figure~\ref{fig:G}).
\end{construction}

\begin{lemma}\label{lem:structure}
$G_{s,k}$ is a connected claw-free graph of order $7t$. Its vertices in $C$ have degree $a=t-1+3k$, its vertices in $B_1\cup\dots\cup B_s$ have degree $b=4k$, and the remaining $3t$ vertices have degree $1$. Moreover, the neighbourhood of every vertex is covered by two cliques.
\end{lemma}

\begin{proof}
The graph has $t+3t+3t=7t$ vertices, it is connected because $C$ is a clique and each $B_i$ is joined to $C_i\neq\emptyset$, and the degrees can be read off from the construction. If $v\in C_i$, then $N(v)$ is covered by the two cliques $C\setminus\{v\}$ and $B_i$. If $w\in B_i$, then $N(w)$ consists of the set $(B_i\setminus\{w\})\cup C_i$, which is a clique because $B_i$ is completely joined to $C_i$, and the pendant neighbour of $w$. A pendant vertex has only one neighbour. An induced claw with centre $x$ would consist of $x$ and three pairwise non-adjacent neighbours of $x$; but if $N(x)$ is covered by two cliques, then by the pigeonhole principle two of any three neighbours of $x$ lie in the same clique and are therefore adjacent. Hence $G_{s,k}$ is claw-free.
\end{proof}

\begin{proposition}\label{prop:formula}
With $t$, $a$ and $b$ as in Lemma~\ref{lem:structure},
\begin{equation}\label{eq:formula}
\frac{R(G_{s,k})}{t}=\frac{t-1}{2a}+\frac{3(3k-1)}{8k}+\frac{3k}{\sqrt{ab}}+\frac{3}{\sqrt b}.
\end{equation}
\end{proposition}

\begin{proof}
The edges inside $C$, inside the cliques $B_i$, between the sets $C_i$ and $B_i$, and at pendant vertices number $\binom t2$, $s\binom{3k}2$, $3sk^2$ and $3sk$, and have weights $1/a$, $1/b$, $1/\sqrt{ab}$ and $1/\sqrt b$, respectively. Divide the sum by $t=sk$.
\end{proof}

\begin{proof}[Proof of Theorem~\ref{thm:counter}]
We bound the four terms of~\eqref{eq:formula}. Since $a=t-1+3k>t-1$, the first term is less than $\frac12$; the second is less than $\frac98$. Since $a>t=sk$ and $b=4k$, we have $\sqrt{ab}>2k\sqrt s$, so the third term is less than $\frac{3}{2\sqrt s}$. The fourth term equals $\frac{3}{2\sqrt k}$. Hence
\[
\frac{R(G_{s,k})}{t}<\frac12+\frac98+\frac32\Bigl(\frac1{\sqrt s}+\frac1{\sqrt k}\Bigr)\le\frac{13}{8}+\frac18=\frac74=\frac{|V(G_{s,k})|}{4t}.
\]
Thus $G_{s,k}$ violates Conjecture~\ref{conj:quarter}. Its order $7t\ge3$, so $f(7t)>7t/4>R(G_{s,k})$, and it also violates Conjecture~\ref{conj:f}.
\end{proof}

For $G_{576,576}$, formula~\eqref{eq:formula} gives $R(G)/|V(G)|\approx\ratiofivesevensix$. Evaluating~\eqref{eq:formula} for $s=k<576$ shows that $G_{k,k}$ is a counterexample if and only if $k\ge\kzero$; the smallest of these graphs has order $7\cdot\kzero^2=2{,}079{,}175$.

\begin{remark}\label{rem:structure}
(a) $G_{s,k}$ is the line graph of a multigraph: take the tree with vertices $r$, $x_i$, $y_{ij}$, $z_{ij}$ ($1\le i\le s$, $1\le j\le 3k$) and edges $rx_i$, $x_iy_{ij}$, $y_{ij}z_{ij}$, and replace each edge $rx_i$ by $k$ parallel edges. The parallel edges correspond to $C_i$, the edges $x_iy_{ij}$ to $B_i$, and the edges $y_{ij}z_{ij}$ to the pendant vertices. For a simple tree $T$ of order $n\ge3$ we have $|V(L(T))|=n-1$, so the Zhang--Wu bound $R(L(T))>n/4$ gives $R(L(T))>|V(L(T))|/4$; the graphs $G_{s,k}$ show that this consequence fails for multigraphs whose underlying simple graph is a tree. For $s,k\ge2$, however, $G_{s,k}$ is not the line graph of a simple graph, so it does not settle the second question in Problem~\ref{prob}. Indeed, four or more pairwise intersecting edges of a simple graph share a common end, so in the line graph of a simple graph two distinct maximal cliques with at least four vertices share at most one vertex; but the maximal cliques $C$ and $C_1\cup B_1$ of $G_{s,k}$, of sizes $sk\ge4$ and $4k\ge8$, share the $k\ge2$ vertices of $C_1$.

(b) Replacing $3k$ by $\lceil ck\rceil$ in Construction~\ref{constr}, for a real number $c>0$, and letting $s=k\to\infty$, the same computation gives
\[
\frac{R(G)}{|V(G)|}\ \longrightarrow\ \frac{c^2+c+1}{2(c+1)(2c+1)}.
\]
This limit is less than $\frac14$ exactly when $c>1$; it equals $\frac{13}{56}$ for $c=3$ and attains its minimum $\sqrt3-\frac32\approx0.2321$ at $c=1+\sqrt3$. Since $\Rp\le H\le R$, the graphs of Theorem~\ref{thm:counter} also satisfy $H(G)<|V(G)|/4$ and $\Rp(G)<|V(G)|/4$.

(c) Every connected graph $G$ of order $n\ge2$ with $\Delta(G)\le4$ satisfies $R(G)>n/4$, claw-free or not. Indeed,
\[
R(G)=\frac12\sum_{v}\sum_{u\in N(v)}\frac{1}{\sqrt{d(u)d(v)}}\ \ge\ \frac{1}{2\sqrt{\Delta}}\sum_{v}\sqrt{d(v)}\ \ge\ \frac{n}{2\sqrt\Delta}\ \ge\ \frac n4,
\]
and the bound is strict: if $\Delta\le3$ the third inequality is strict, and if $\Delta=4$ the second one is. Hence every counterexample to Conjecture~\ref{conj:quarter} has maximum degree at least $5$.
\end{remark}

\begin{problem}\label{prob}
Determine $\inf R(G)/|V(G)|$ over all connected claw-free graphs $G$; by Remark~\ref{rem:structure}(b) it is at most $\sqrt3-\frac32$. Does $R(L(F))>|E(F)|/4$ hold for every connected simple graph $F$ with at least two edges?
\end{problem}

\section*{Declaration of generative AI use}
Large language models were used in writing this paper. All proofs were independently verified and simplified, and all results, formulas and numerical values were independently checked, including by computer calculations.

\end{document}